\documentclass[11pt]{article}
\usepackage[utf8]{inputenc}
\usepackage[english]{babel}
\usepackage{amssymb,amsmath}
\usepackage[usenames, dvipsnames]{color}
\usepackage{amsthm}
\usepackage{cite}
\usepackage{graphicx}
\usepackage{forest}
\usepackage{adjustbox}
\usepackage{float}
\usepackage{tabularx}
\let\OLDthebibliography\thebibliography
\renewcommand\thebibliography[1]{
  \OLDthebibliography{#1}
  \setlength{\parskip}{0pt}
  \setlength{\itemsep}{0pt plus 0.3ex}
}
\theoremstyle{definition}

\newtheorem{example}{Example}

\theoremstyle{plain}

\newtheorem{proposition}{Proposition}
\newtheorem{conjecture}{Conjecture}
\newtheorem{theorem}{Theorem}
\newtheorem{lemma}{Lemma}

\begin{document}
\title{The orbit series tree as an invariant of quandles}
\author{Baojun Li, Timur Nasybullov, Xueqi Yan}
\date{}
\maketitle
\begin{abstract}
 For finite  quandles $Q$ from the class $t\mathcal{OS}$ we study properties of the orbit series tree $\Gamma(Q)$. We find the necessary conditions, the sufficient conditions, and the necessary and sufficient conditions for a finite tree to be an orbit series tree of some finite quandle from the class $t\mathcal{OS}$. We also find the families of finite quandles from the class $t\mathcal{OS}$ which are recognizable by its orbit series tree in the class $t\mathcal{OS}$. Moreoeve, we formulate a conjecture that the found families of quandles are the only quandles which are recognizable by its orbit series tree in the class $t\mathcal{OS}$.

~
\end{abstract}

\section{Introduction}
A quandle is an algebraic structure  whose axioms are derived from the Reidemeister moves on oriented link diagrams. They were first introduced by Joyce \cite{Joyce} and Matveev \cite{Matveev} as an invariant for knots in $\mathbb{R}^3$. More precisely,  to each oriented diagram $D_K$ of an oriented knot $K$ in $\mathbb{R}^3$ one can associate the quandle $Q(K)$ which does not change if we apply the Reidemeister moves to the diagram $D_K$. The knot quandle $Q(K)$ can be constructed as the quotient of the free quandle $FQ_n$ on the $n$ arcs of $D_K$ by relations which can be obtained from the crossings of $D_K$. Joyce and Matveev proved that two knot quandles $Q(K_1)$ and $Q(K_2)$ are isomorphic if and only if there is a (probably, reversing orientation) homeomorphism of the ambient space $\mathbb{R}^3$ which maps $K_1$ to $K_2$. Over the years, quandles have been investigated by various authors in order to construct new invariants for knots and links (see, for example, \cite{Carter, Kamada, Nelson}). Thanks to its relations with the Yang-Baxter equation quandles can be applied for constructing representations of virtual braid groups and invariants of virtual links\cite{BarNasmult1, BarNasmult2, BarNasmult3, Bardakobandothers}.

The knot quandle is a very strong invariant for knots in $\mathbb{R}^3$, however, usually it is very difficult to determine if two knot quandles are isomorphic \cite{BTMM}. Sometimes homomorphisms from knot quandles to simpler quandles provide useful information which helps to understand whether two knot quandles are isomorphic. This leads to the necessity of studying broader classes of quandles from the algebraic point of view. Algebraic properties of quandles including their automorphisms and residual properties have been investigated, for example, in \cite{BDS, BNS, BSS, BiaBon, Clark, HosSha, JPSZ, NelWon, Nosaka}. A (co)homology theory for quandles and racks has been developed in \cite{Carter2, Fenn1, Fenn2, Nosaka2013} that led to stronger invariants for knots and links.  Many new constructions of quandles have been introduced, for example, in \cite{BarNasSingBiquandle, BarNas, BonCraWhi, Crans-Nelson, MarNas}. 

Another approach to the problem of determining whether two knot quandles are isomorphic or not is the study of quandle invariants, that is the functions defined on the set of all quandles, which have same value on isomorphic quandles. Quandle
invariants play an important role in the construction of new invariants in knot theory \cite{Carter, Nelpol, Nosaka2013, GilNel,CarElSai}.

The present work is devoted to the study of properties of the orbit series tree $\Gamma(Q)$ of a quandle $Q$, a quandle invariant introduced in \cite{BonCraNasWhi}. The orbit series tree describes the arrangement of subquandles within a given quandle. For each quandle $Q$, one can construct a tree $\Gamma(Q)$ whose vertices are the quandle itself, its orbits, the orbits of its orbits, and so on. Two vertices are connected by an edge if and only if one vertex is an orbit in the other vertex. An isomorphism of quandles induces an isomorphism of their orbit series trees. Therefore, the tree $\Gamma(Q)$ is a quandle invariant. 

The main questions that arise when working with invariants are to understand which values an invariant can take (the realization problem) and what the discriminating power of the invariant is (the recognition problem). In the present work in the context of invariant $\Gamma(Q)$ these questions are formulated as follows.
\begin{itemize}
\item \textbf{Realization problem.} Which trees are realizable as orbit series trees of finite quandles?
\item \textbf{Recognition problem.} Which finite quandles are recognizable by its orbit series trees?
\end{itemize}

The main results on the realization problem are the necessary conditions (Theorem~\ref{neccondtree}), the sufficient conditions (Theorem~\ref{sufcon}) and the necessary and sufficient conditions (Theorem~\ref{necsugcon}) for a finite tree to be an orbit series tree of a finite quandle from the class $t\mathcal{OS}$. The necessary conditions and the sufficient conditions are formulated in terms of basic number theory, the necessary and sufficient conditions are formulated in terms of groups acting on rooted trees. The main result on the recognition problem says that under certain conditions the only finite quandles from $t\mathcal{OS}$ which are recognizable by its orbit series tree in the class $t\mathcal{OS}$ are $T_n, T_{m,n}$ for appropriate $m,n\in \mathbb{N}$ (Theorem~\ref{theorem about recognizablity}). Moreover for the recognition problem we formulate the following conjecture, which we believe is true.\medskip

\noindent\textbf{Conjecture~\ref{conj1}.} {\it A finite quandle $Q$ from $t\mathcal{OS}$ is recognizable by its orbit series tree in $t\mathcal{OS}$ if and only if $Q\simeq T_n$ or $Q\simeq T_{m,n}$ for appropriate $m,n\in \mathbb{N}$.}\medskip

\noindent \textbf{Acknowledgements.} The first and the second author were supported by a National Natural Science Foundation of China (12371021).

\section{Preliminaries}
In the present section we give the necessary definitions and introduce preliminary results which will be used in the consequent sections.
\subsection{Quandles}
A {\it quandle} $Q=(Q,\triangleright)$ is an algebraic system equipped with a binary operation $\triangleright$ satisfying the following three axioms:
\begin{enumerate}
\item $a \triangleright a = a$ for all $a \in Q$,
\item for every $a \in Q$, the map $L_a : b \mapsto a \triangleright b$ is a bijection of $Q$,
\item $a \triangleright (b \triangleright c) = (a \triangleright b) \triangleright (a \triangleright c)$ for all $a, b, c \in Q$.
\end{enumerate}

Throughout the text we plan to periodically refer to the following examples of quandles.
\begin{example}
Let $X$ be an arbitrary set, and the operation $\triangleright$ is defined on $X$ by the rule $x \triangleright y = y$ for all $x,y\in X$. Then $Q = (X, \triangleright)$ is a quandle which is called \textit{the trivial quandle} on $X$. If $|X|=n$, then the trivial quandle on $X$ is denoted by $T_n$.
\end{example}

\begin{example}\label{tmn}
For a pair of positive integers $m,n$, the set
$\{x_0,x_1,\dots, x_{m-1}, y_0,y_1, \dots, y_{n-1}\}$
with the operation  $\triangleright$ defined by the rules
\begin{align*}
x_i \triangleright x_j &= x_j,&&i,j=0,1,\dots, m-1,\\
y_i \triangleright y_j &= y_j, &&i,j=0,1,\dots,n-1,\\
y_i \triangleright x_j &= x_{j+1 \,({\rm mod}\,m)},&&i=0,1,\dots,n-1, j=0,1,\dots,m-1,\\
x_i \triangleright y_j &= y_{j+1 \,({\rm mod}\,n)}, &&i=0,1,\dots,m-1,j=0,1,\dots,n-1
\end{align*}
forms a quandle. This quandle is denoted by $T_{m,n}$. If $m=n=1$, then $T_{1,1}=T_2$.
\end{example}

The following way to construct a quandle from given quandles is introduced in \cite[Proposition~11]{BarNasSin}.
\begin{example}\label{union quandle} Let $Q=(Q,\triangleright)$, $P=(P,*)$ be quandles. Then the disjoint union $Q\sqcup P$ with the operation $\circ$ given by the rules 
$$
x\circ y=\begin{cases}x\triangleright y & x,y\in Q,\\
x * y &x,y\in P,\\
y,&x\in Q, y\in P,~\text{or}~x\in P, y\in Q
\end{cases}
$$
forms a quandle. This quandle is denoted by $Q\sqcup P$ and is called {\it the union quandle} of $Q$ and $P$. This construction in a clear way can be extended from two quandles to the family of quandles $\{Q_i~|~i\in I\}$. The inion quandle in this situation is denoted by $\sqcup_{i\in I}Q_i$.
\end{example}
\begin{example}\label{product quandle quandle} Let $Q=(Q,\triangleright)$, $P=(P,*)$ be quandles. Denote by $Q\times P$ the set $\{(q,p)~|~q\in Q, p\in P\}$  with the operation $\circ$ given by the formula $(q_1,p_1)\circ (q_2,p_2)=(q_1\triangleright q_2,p_1*p_2)$ for $q_1,q_2\in Q$, $p_1,p_2\in P$. It is easy to see that $Q\times P$ is a quandle. This quandle is called {\it the direct product of quandles $Q$, $P$}.  This construction in a clear way can be extended from two quandles to the family of quandles $\{Q_i~|~i\in I\}$. The resulting quandle in this situation is denoted by $\prod_{i\in I}Q_i$.
\end{example}

\subsection{Orbits of quandles}
It follows from the second and the third quandle axioms that, for every $a \in Q$, the map $L_a$ is a bijection satisfying
\begin{align*}
L_a(b \triangleright c) = L_a(b) \triangleright L_a(c)
\end{align*}
for all $b,c \in Q$. Hence, $L_a$ is an automorphism of $Q$. Such automorphisms are called \emph{inner automorphisms}. The group ${\rm Inn}(Q) = \langle L_a \mid a \in Q\rangle$, generated by the automorphisms $L_a$ for all $a \in Q$, is called the \emph{group of inner automorphisms} of $Q$. An element of ${\rm Inn}(Q)$ is called an \emph{inner automorphism} of $Q$. 

The group of inner automorphisms of $Q$ acts naturally on $Q$. The \emph{orbit} of an element $x \in Q$ is the set ${\rm Orb}(x,Q) = \{L(x) \mid L \in {\rm Inn}(Q)\}$. Every orbit is a subquandle of $Q$. Moreover, the orbits form a partition of $Q$. Let us introduce several examples.
\begin{example}
The quandle $T_{m,n}$ from Example~\ref{tmn} has two orbits:
\begin{align*}
{\rm Orb}(x,T_{m,n})
&= \{x_0,\dots,x_{m-1}\},~\text{for any }x\in\{x_0,\dots,x_{m-1}\},\\
{\rm Orb}(y,T_{m,n})
&= \{y_0,\dots,y_{n-1}\},~\text{for any }y\in\{y_0,\dots,y_{n-1}\}.
\end{align*}
Each of these orbits is a trivial subquandle of $T_{m,n}$.
\end{example}
\begin{example}
If $x$ is an element from the union quandle $Q\sqcup P$ from Example~\ref{union quandle}, then 
\begin{align*}
{\rm Orb}(x,Q\sqcup P)=\begin{cases}{\rm Orb}(x,Q),&x\in Q,\\
{\rm Orb}(x,P),&x\in P.
\end{cases}
\end{align*}
Hence, the set of orbits of $Q\sqcup P$ is the union of the set of orbits of $Q$ and the set of orbits of $P$.
\end{example}
\begin{example}\label{orbit of product quandles}
If $(x,y)$ is an element from the direct product $Q\times P$ from Example~\ref{product quandle quandle}, then it is easy to show that
$${\rm Orb}((x,y),Q\times P)={\rm Orb}(x,Q)\times {\rm Orb}(y,P).$$
\end{example}

A quandle $Q$ is said to be {\it connected} if $Q={\rm Orb}(x,Q)$ for some $x\in Q$. Otherwise $Q$ is called {\it disconnected}. Trivial quandle $T_n$ is connected if and only if $n=1$, quandles $T_{m,n}$ are always disconnected.

\begin{lemma}\label{normal}
Let $Q$ be a quandle, $P$ be an orbit of $Q$, $H=\langle L_a~|~a\in P\rangle$. Then $H\unlhd {\rm Inn}(Q)$.
\end{lemma}
\begin{proof}We have to prove that for every $\psi\in H$, $\varphi\in Q$ the element $\varphi\psi\varphi^{-1}$ belongs to $H$. First, consider a generator $\psi=L_a$ of $H$. For every $b\in Q$ we have
\begin{align*}
\varphi\psi\varphi^{-1}(b)=\varphi\bigl(\psi(\varphi^{-1}(b))\bigr)=\varphi\bigl(a\triangleright\varphi^{-1}(b)\bigr)=\varphi(a)\triangleright b=L_{\varphi(a)}(b).
\end{align*}
Since $b$ is arbitrary, from the obtained equality we have the following equality which we are going to use throughout the paper
\begin{equation}
\label{conjugation rule}\varphi L_a\varphi^{-1}=L_{\varphi(a)}.
\end{equation}
Since $a\in P$, and every inner automorphism preserves each orbit, we have $\varphi(a)\in P$, and therefore $\varphi L_a\varphi^{-1}=L_{\varphi(a)}\in H$. The same argument gives $\varphi L_a^{-1}\varphi^{-1}\in H$. 

Now, since $H$ is generated by the elements $L_a$ for $a\in P$, any element $\psi\in H$ can be written in the form $\psi=L_{a_1}^{\epsilon_1}L_{a_2}^{\epsilon_2}\dots L_{a_n}^{\epsilon_n}$, where $a_i\in P$ and $\epsilon_i\in\{1,-1\}$. Hence,
$$
\varphi\psi\varphi^{-1}=\left(\varphi L_{a_1}^{\epsilon_1}\varphi^{-1}\right)\left(\varphi L_{a_2}^{\epsilon_2}\varphi^{-1}\right)\dots\left(\varphi L_{a_n}^{\epsilon_n}\varphi^{-1}\right).
$$
Each factor belongs to $H$ by the argument above, therefore, their product also belongs to $H$. Thus, $H\unlhd {\rm Inn}(Q)$.
\end{proof}

Let $Q=Q_0$ be a quandle and $x_0\in Q_0$. 
Let \(Q_1={\rm Orb}(x_0,Q_0)\) and choose an element $x_1\in Q_1$. 
Next, set \(Q_2={\rm Orb}(x_1,Q_1)\) and choose an element $x_2\in Q_2$. 
Continuing recursively, for each $i\geq 1$, choose an element \(x_i\in Q_i={\rm Orb}(x_{i-1},Q_{i-1})\)
and let \(Q_{i+1}={\rm Orb}(x_i,Q_i),\)
we obtain a sequence of subquandles
\begin{align*}
Q=Q_0\geq Q_1\geq Q_2\geq\dots
\end{align*}
Such a series of subquandles is called the \emph{orbit series} defined by the elements \(\{x_i\mid i\in\mathbb{N}\}.\)
Note that the same orbit series can be obtained by different sequences of elements.

We say that a quandle $Q$ satisfies the \emph{trivializing orbit series condition} if every orbit series stabilizes at the trivial quandle $T_1$, i.~e., there exists $k\in\mathbb{N}$ such that \(Q_k=T_1.\)
The class of quandles satisfying this condition is denoted by $t\mathcal{OS}$. The class of quandles for which every orbit series stabilizes at the trivial quandle $T_1$ in at most $n$ steps is denoted by $t\mathcal{OS}_n$. It is clear that \(t\mathcal{OS}_n\subset t\mathcal{OS}\) for each~$n$. The families $t\mathcal{OS}$, $t\mathcal{OS}_n$ were defined in \cite{BonCraNasWhi}.
 
\begin{example} For all positive integers $m,n$ we have $T_n\in t\mathcal{OS}_1\subset t\mathcal{OS}$, and $T_{m,n}\in t\mathcal{OS}_2\subset t\mathcal{OS}$.
\end{example}
\begin{lemma}\label{nilpinaut}
Let $Q$ be a finite quandle from $t\mathcal{OS}$, then ${\rm Inn}(Q)$ is nilpotent.
\end{lemma}
\begin{proof} Every orbit series of a finite quandle strictly decreases until it stabilizes. Since $Q$ is finite and $Q\in t\mathcal{OS}$, we have $Q \in t\mathcal{OS}_{|Q|}$. From \cite[Proposition 5.13]{BonCraNasWhi} it follows that every quandle from $t\mathcal{OS}_{n}$ is locally reductive, hence $Q$ is locally reductive. From \cite[Theorem 3.11]{BonCraNasWhi} it follows that every finite locally reductive quandle is reductive, hence, $Q$ is reductive. From \cite[Proposition 3.2]{BonCraNasWhi} it follows that a quandle is reductive if and only if its inner automorphism group is nilpotent. Hence, ${\rm Inn}(Q)$ is nilpotent.
\end{proof}
Since Lemma~\ref{nilpinaut} is an auxiliary  statement, and the proof of this lemma is a combination of results from \cite{BonCraNasWhi}, we decided not to give explicit definitions of reductive and locally reductive quandles. In this paper this families of quandles appear only in the proof of Lemma~\ref{nilpinaut}.
\subsection{Rooted trees}
{\it A rooted tree} is a tree in which one distinguished vertex is designated as the root. This choice induces a natural orientation of the edges away from the root. The rooted tree is a classical object, however, since we are going to introduce several operations on the set of rooted trees, we decided to introduce two simple examples of rooted trees.
\begin{example}\label{examplerootedtree}The figure below depicts two rooted trees. The distinguished vertex of each tree is the top vertex.
\begin{figure}[H]
\begin{center}
\includegraphics[height=24mm]{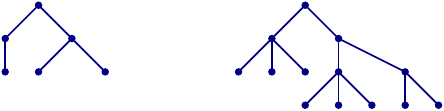}
\caption{Rooted trees $\Gamma_1$ (on the left) and $\Gamma_2$ (on the right).}
\end{center}
For a rooted tree $\Gamma$ denote by $h(\Gamma)$ the height of $\Gamma$, that is the maximal distance between the root of $\Gamma$ and the leaf of $\Gamma$ among all leaves of $\Gamma$. For the trees $\Gamma_1,\Gamma_2$ from Example~\ref{examplerootedtree} we have $h(\Gamma_1)=2$, $h(\Gamma_2)=3$.
\end{figure}
\end{example}

For rooted trees $\Gamma_1,\Gamma_2,\dots,\Gamma_n$ denote by $\#(\Gamma_1,\Gamma_2,\dots,\Gamma_n)$ the rooted tree obtained from $\Gamma_1,\Gamma_2,\dots,\Gamma_n$ by identifying their roots into a single vertex which is the root of $\#(\Gamma_1,\Gamma_2,\dots,\Gamma_n)$. We say that {\it $\#(\Gamma_1,\Gamma_2,\dots,\Gamma_n)$ is obtained from $\Gamma_1,\Gamma_2,\dots,\Gamma_n$ by gluing the roots}.
\begin{example}For the trees $\Gamma_1,\Gamma_2$ from Example~\ref{examplerootedtree} the tree $\#(\Gamma_1,\Gamma_2)$ is depicted on the figure below. The tree $\Gamma_1$ is depicted in red, the tree $\Gamma_2$ is depicted in green, the shared root is depicted in blue.
\begin{figure}[H]
\begin{center}
\includegraphics[height=24mm]{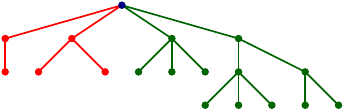}
\caption{The rooted tree $\#(\Gamma_1,\Gamma_2)$.}
\end{center}
\end{figure}
\end{example}

For rooted trees $\Gamma_1,\Gamma_2,\dots,\Gamma_n$ and the vertex $x$ which doesn't belong to $\Gamma_1,\Gamma_2,\dots,\Gamma_n$ denote by $\#(x,\Gamma_1,\Gamma_2,\dots,\Gamma_n)$ the rooted tree obtained from $\Gamma_1,\Gamma_2,\dots,\Gamma_n$ by joining their roots to $x$ by an edge. We say that {\it $\#(x,\Gamma_1,\Gamma_2,\dots,\Gamma_n)$ is obtained from $\Gamma_1,\Gamma_2,\dots,\Gamma_n$ by gluing their roots to the vertex $x$}.
\begin{example}For the trees $\Gamma_1,\Gamma_2$ from Example~\ref{examplerootedtree} the tree $\#(x,\Gamma_1,\Gamma_2)$ is depicted on the figure below. The tree $\Gamma_1$ is depicted in red, the tree $\Gamma_2$ is depicted in green.
\begin{figure}[H]
\begin{center}
\includegraphics[height=32mm]{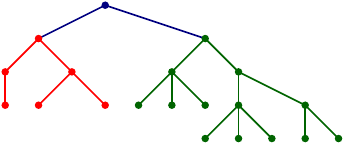}
\caption{The rooted tree $\#(x,\Gamma_1,\Gamma_2)$.}
\end{center}
\end{figure}
\end{example}

A rooted tree is called {\it level-regular} if all vertices at the same distance from the root have the same degree.
\begin{example}\label{examplelevelregular}The figure below depicts an example of a level-regular tree. All vertices at the distance $1$ from the root have degree $3$, all vertices at the distance $2$ from the root have degree $4$, all vertices at the distance $3$ from the root have degree $1$.
\begin{figure}[H]
\begin{center}
\includegraphics[height=24mm]{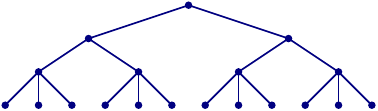}
\caption{Level regular tree $\Gamma$.}
\end{center}
\end{figure}
\end{example}
It is clear that every finite level-regular tree $\Gamma$ of height $k$ is uniquely determined by a tuple of positive integers $(n_1,n_2,\dots,n_k)$, where $n_i$ denotes the number of children of each vertex at level $i-1$ of the tree $\Gamma$. We denote such a tree by $\Gamma(n_1,n_2,\dots,n_k)$. For the tree $\Gamma$ from Example~\ref{examplelevelregular} we have $\Gamma=\Gamma(2,2,3)$. The symbol $\Gamma()$ denotes the rooted tree with one vertex.
\subsection{Orbit series trees of quandles}
Let $Q$ be a quandle. Denote by $V(Q)$ the set of subquandles of $Q$ defined inductively by the following two rules
\begin{enumerate}
\item $Q \in V(Q)$;
\item if $P \in V(Q)$ and $R$ is an orbit in $P$, then $R \in V(Q)$.
\end{enumerate}
In other words, $V(Q)$ consists of the quandle $Q$ itself, all of its orbits, the orbits of its orbits, and so on.  The graph $\Gamma(Q)=(V(Q),E(Q))$ with the set of vertices $V(Q)$ and the set of edges 
$$
E(Q)=
\left\{
(P,R)\mid P,R\in V(Q),\ R={\rm Orb}(x,P)\text{ for some }x\in P
\right\}
\setminus
\left\{
(P,P)\mid P\in V(Q)
\right\},
$$
is called \emph{the orbit series tree} of $Q$. The orbit series tree is a rooted tree. Its root is the quandle $Q$ itself. If $Q\in t\mathcal{OS}$, then the leaves of $\Gamma(Q)$ correspond to the elements of $Q$. 
\begin{example}
The figure below depicts orbit series trees of quandles $T_n$ for $n\geq 2$ and $T_{m,n}$ for $n,m\geq 2$.
\begin{figure}[H]
\begin{center}
\includegraphics[height=24mm]{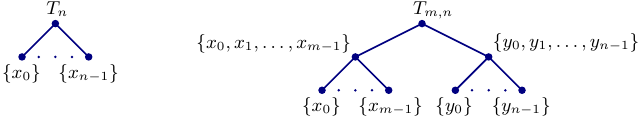}
\caption{The orbit series trees $\Gamma(T_n)$ (on the left) and $\Gamma(T_{m,n})$ (on the right).}
\label{diforbtreetriv}
\end{center}
\end{figure}
\end{example}
The following statement follows directly from the definition of the orbit series tree.
\begin{lemma}\label{orbit tree from trees of orbits}Let $Q$ be a quandle with orbits $P_1,P_2,\dots,P_n$ for $n\geq2$. Then 
$$\Gamma(Q)=\#(Q,\Gamma(P_1),\Gamma(P_2),\dots,\Gamma(P_n)).$$
\end{lemma}

The following statement easily follows from the definition of the orbit series tree and the fact that for quandles $Q,P$ the set of orbits of $Q\sqcup P$ is the union of the set of orbits of $Q$ and the set of orbits of~$P$.
\begin{lemma}\label{union tree} Let $Q_1,Q_2,\dots,Q_n$ be disconnected quandles. Then 
$$\Gamma(Q_1\sqcup Q_2\sqcup\dots\sqcup Q_n)=\#(\Gamma(Q_1),\Gamma(Q_2),\dots,\Gamma(Q_n)).$$
\end{lemma}
\section{Necessary conditions for a rooted tree to be an orbit series tree of a finite quandle from $t\mathcal{OS}$}
In this section we find necessary conditions for a rooted tree to be an orbit series tree of a finite quandle from $t\mathcal{OS}$. Since by Lemma~\ref{orbit tree from trees of orbits} for a quandle $Q$ with $n\geq 2$ orbits $P_1,P_2,\dots,P_n$ we have 
$$\Gamma(Q)=\#(Q,\Gamma(P_1),\Gamma(P_2),\dots,\Gamma(P_n)),$$
it is reasonable to understand what are the orbit series trees $\Gamma(P_1),\Gamma(P_2),\dots,\Gamma(P_n)$ of orbits of the quandle. The following statement helps to understand the structure of these trees.
\begin{lemma}\label{structure trees1} 
    Let $Q$ be a quandle and let $P$ be an orbit of $Q$. Then, for any $x,y\in P$, the quandles ${\rm Orb}(x,P)$ and ${\rm Orb}(y,P)$ are isomorphic.
\end{lemma}
\begin{proof}
Since $x,y$ belong to the same orbit of the quandle $Q$, there exists an inner automorphism $\varphi\in {\rm Inn}(Q)$ such that $\varphi(x)=y$. We prove that $\varphi$ is an isomorphism from ${\rm Orb}(x,P)$ to ${\rm Orb}(y,P)$. The fact that $\varphi$ preserves the quandle operation follows from the inclusion $\varphi\in {\rm Inn}(Q)$. It remains to show that $\varphi$ indeed maps ${\rm Orb}(x,P)$ onto ${\rm Orb}(y,P)$.

First, we prove that $\varphi({\rm Orb}(x,P))\subseteq {\rm Orb}(y,P)$. Let $a\in {\rm Orb}(x,P)$. Then, for some inner automorphism $\psi\in \langle L_t~|~t\in P\rangle$, we have $a=\psi(x)$. Hence, 
\[
\varphi(a)=\varphi\psi(x)=(\varphi\psi\varphi^{-1})(y),
\]
and since by Lemma~\ref{normal} the automorphism $\varphi\psi\varphi^{-1}$ belongs to $\langle L_t~|~t\in P\rangle$ , the element $\varphi(a)$ belongs to ${\rm Orb}(y,P)$. Therefore,
 $\varphi({\rm Orb}(x,P))\subseteq {\rm Orb}(y,P)$.

Conversely, let us prove that ${\rm Orb}(y,P)\subseteq \varphi({\rm Orb}(x,P))$. Let $a\in {\rm Orb}(y,P)$. Then, for some inner automorphism $\psi\in \langle L_t~|~t\in P\rangle$, we have $a=\psi(y)$. Thus,
\[
a=\psi(y)=\psi\varphi(x)
=\varphi((\varphi^{-1}\psi\varphi)(x)),
\]
and since by Lemma~\ref{normal} the automorphism $\varphi^{-1}\psi\varphi$ belongs to  $\langle L_t~|~t\in P\rangle$, the element
$(\varphi^{-1}\psi\varphi)(x)$ belongs to ${\rm Orb}(x,P)$. Hence, $a=\varphi((\varphi^{-1}\psi\varphi)(x))$, and therefore ${\rm Orb}(y,P)\subseteq \varphi({\rm Orb}(x,P))$.

Combining the two inclusions, we obtain the equality $\varphi({\rm Orb}(x,P))={\rm Orb}(y,P)$.
\end{proof}

From Lemma~\ref{structure trees1} it follows that if $P$ is an orbit of $Q$, then the tree $\Gamma(P)$ is level-regular. Moreover, if $\Gamma(P)=\Gamma(n_1,n_2,\dots,n_k)$, then $n_i\geq 2$ for all $i=1,2,\dots,k$. Indeed, suppose that $P_1=P$ has $n_1$ orbits. Then $n_1$ edges emanate from the root of the tree $\Gamma(P_1)$. These edges lead to vertices labeled by the orbits of the quandle $P_1$ (the vertices at level $1$ of the tree $\Gamma(P_1)$). By Lemma~\ref{structure trees1}, all orbits of the quandle $P_1$ are isomorphic.

Let $P_2$ be any orbit of the quandle $P_1$, and suppose that $P_2$ has $n_2$ orbits. Then, in the tree $\Gamma(P_1)$, $n_2$ edges emanate from each vertex at level $1$. These edges lead to vertices labeled by the orbits of the orbits of the quandle $P_1$ (the vertices at level $2$ of the tree $\Gamma(P_1)$). By Lemma~\ref{structure trees1}, these quandles are isomorphic.

Let $P_3$ be any orbit of the quandle $P_2$, and suppose that $P_3$ has $n_3$ orbits. Then, in the tree $\Gamma(P_1)$, $n_3$ edges emanate from each vertex at level $2$. These edges lead to vertices labeled by the orbits of the orbits of the quandle $P_3$ (the vertices at level $3$ of the tree $\Gamma(P_1)$). By Lemma~\ref{structure trees1}, these quandles are isomorphic.

Continuing in the same way, we conclude that, for every $r\geq 1$, the same number $n_r$ of edges emanates from each vertex at level $r$ (that is, from each vertex at distance $r$ from the root) in the tree $\Gamma(P)$. Hence $\Gamma(P)$ is a level-regular tree.

If $\Gamma(P)$ is a finite tree, then $\Gamma(P)=\Gamma(n_1,n_2,\dots,n_k)$, where $k$ is the height of $\Gamma(P)$. From the definition of the orbit series tree it follows that each vertex of $\Gamma(P)$ has either at least $2$ children (if the vertex is labeled by a disconnected subquandle of $P$, then the number of children of the vertex is equal to the number of orbits of this subquandle) or $0$ children (if the vertex is labeled by a connected subquandle of $P$, then the vertex doesn't have any children). Since $n_i$ denotes the number of children of each vertex at level $i-1$ of the tree $\Gamma(P)=\Gamma(n_1,n_2,\dots,n_k)$, we conclude that $n_i\geq 2$ for all $i=1,2,\dots,k$.

For a positive integer $n$ denote by ${\rm rad}(n)$ the radical of $n$, that is the product of distinct prime divisors of $n$. The following statement gives a necessary condition for a tree to be an orbit series tree of an orbit of a finite quandle from $t\mathcal{OS}$.
\begin{lemma}\label{structure trees} 
    Let $Q$ be a finite quandle from $t\mathcal{OS}$, $P$ be an orbit of $Q$. Then the tree $\Gamma(P)$ is level-regular. Moreover, if 
$$\Gamma(P)=\Gamma(n_1,n_2,\dots,n_k),$$ 
then $n_i\geq 2$ for all $i=1,2,\dots,k$, and ${\rm rad}(n_{i+1})$ divides ${\rm rad}(n_i)$ for all $i=1,2,\dots,k-1$.
\end{lemma}
\begin{proof} Let $G={\rm Inn}(Q)|_P$, $a\in P$ be a fixed element of $P$, and $H={\rm Stab}_G(a)$ be the stabilizer of~$a$. Since $P$ is an orbit of $Q$, the group $G$ acts transitively on $P$, and $P={\rm Orb}(a,Q)$. By the Orbit-stabilizer theorem we have $|P|=|G:H|$, and the bijection $\theta:P\to G/H=\{gH~|~g\in G\}$ is given by the rule $\theta(x)=\varphi H$, where $\varphi\in G$ is such that $\varphi(a)=x$.

Denote by $\lambda=L_a|_P$, and denote by $*$ the binary operation on $G/H=\{gH~|~g\in G\}$ given by the rule $\varphi H*\psi H=\varphi \lambda\varphi^{-1}\psi H$. Let us prove that $(G/H,*)$ is a quandle. For a fixed $\varphi\in G$ we have 
$$\varphi H*\varphi H=\varphi\lambda\varphi^{-1}\varphi H=\varphi\lambda H,$$
and since $\lambda(a)=L_a(a)=a$, we have $\lambda\in H$, $\lambda H=H$, and $\varphi H*\varphi H=\varphi H$. Therefore the first quandle axiom holds.
 For $\varphi, \psi\in G$ we have
$$\varphi H*(\varphi\lambda^{-1}\varphi^{-1}\psi H)=\varphi\lambda\varphi^{-1}\varphi\lambda^{-1}\varphi^{-1}\psi H=\psi H,$$ 
hence for each $\psi \in G$ there exists $\mu=\varphi\lambda\varphi^{-1}\psi\in G$ such that $\varphi H*\mu H=\psi H$, therefore, the left multiplication by $\varphi H$ is a bijection of $G/H$, and the second quandle axiom holds. Finally, for $\varphi,\psi,\mu \in G$ we have the equalities
\begin{align*}
\varphi H*(\psi H*\mu H)&=\varphi H*(\psi \lambda\psi^{-1}\mu H)\\
&=\varphi\lambda\varphi^{-1}\psi \lambda\psi^{-1}\mu H\\
(\varphi H*\psi H)*(\varphi H*\mu H)&=(\varphi\lambda\varphi^{-1}\psi H)*(\varphi\lambda\varphi^{-1}\mu H)\\
&=\varphi\lambda\varphi^{-1}\psi\lambda\psi^{-1}\varphi\lambda^{-1}\varphi^{-1}\varphi\lambda\varphi^{-1}\mu H\\
&=\varphi\lambda\varphi^{-1}\psi \lambda\psi^{-1}\mu H,
\end{align*}
hence, the third quandle axiom holds, and  $(G/H,*)$ is a quandle.

Let us prove that the map $\theta:P\to G/H$ given by the rule $\theta(\varphi(a))=\varphi H$ is an isomorphism of quandles $(P,\triangleright)$, and $(G/H,*)$. The fact that $\theta$ is bijective follows from the Orbit-stabilizer theorem. Let us prove that $\theta$ is a homomorphis. For $\varphi(a),\psi(a)\in P$ using equality~(\ref{conjugation rule}) we have 
$$
\theta(\varphi(a)\triangleright \psi(a))=\theta(L_{\varphi(a)}|_P\psi(a))=\theta(\varphi\lambda\varphi^{-1}\psi(a))=\varphi\lambda\varphi^{-1}\psi H=\varphi H * \psi H=\theta(\varphi(a))*\theta(\psi(a)),
$$
therefore, $P$ is isomorphic to $(G/H,*)$.

Since by Lemma~\ref{nilpinaut} the groups $G$, $H$ are finite nilpotent, they can be decomposed into the direct product of its Sylow subgroups
$G=\prod G_p$, $H=\prod H_p$, where $G_p$ is the Sylow $p$-subgroup of $G$, $H_p=G_p\cap H$, and the direct products are taken among all prime divisors $p$ of $|G|$. In this settings we have $G/H=\prod G_p/H_p$. Decompose $\lambda\in G=\prod G_p$ as the product $\lambda=\prod\lambda_p$. Then the quandle $(G/H,*)$ can be written as the direct product of quandles
$$(G/H,*)=\prod (G_p/H_p,*_p),$$
where the operation $*_p$ is given by the rule $\varphi H_p *_p\psi H_p=\varphi\lambda_p\varphi^{-1}\psi H_p$. Since $P$ is isomorphic to $(G/H,*)$, we have the equality 
$$P=\prod Q_p,$$
where $Q_p$ is a quandle such that $|Q_p|$ is a power of $p$, $Q_p$ has the transitive group of automorphisms, and $Q_p\in t\mathcal{OS}$. 

By the argument similar to the proof of Lemma~\ref{structure trees1} it is easy to show that all orbit of $Q_p$ are isomorphic, hence, since $|Q_p|$ is a power of $p$, the number of orbits of $Q_p$ is divisible by $p$. Therefore when we consider the orbit series tree of $Q_p$ at every nonterminal level, the number of orbits is a positive power of $p$, the relevant orbit sizes are powers of $p$, and the orbit sizes are equal. On the terminal level each orbit is a singleton.

Since by Example~\ref{orbit of product quandles}, the orbit of the direct product of quandles is the direct product of orbits, the prime $p$ occurs as the divisor of elements from the sequence $n_1,n_2,\dots,n_k$ (where $n_1,n_2,\dots,n_k$ are numbers from the formulation of the theorem, where $\Gamma(P)=\Gamma(n_1,n_2,\dots,n_k)$) for an initial segment and cannot reappear after disappearing. The lemma is proved.
\end{proof}

From Lemma~\ref{orbit tree from trees of orbits} and Lemma~\ref{structure trees} we have the following statement which gives the necessary condition for a rooted tree to be an orbit series tree of a finite quandle from $t\mathcal{OS}$.
\begin{theorem}\label{neccondtree} Let $\Gamma$ be a finite rooted tree. If $\Gamma$ is an orbit series tree of a finite quandle from $t\mathcal{OS}$, then either $\Gamma=\Gamma()$ is a single root, or
$$\Gamma=\#(x,\Gamma_1,\Gamma_2,\dots,\Gamma_n),$$ 
where $n\geq 2$, $\Gamma_1,\Gamma_2,\dots,\Gamma_n$ are level-regular trees such that $\Gamma_i=\Gamma(n_{1}^i,n_{2}^i,\dots,n_{k_i}^i)$, $n_{j}^i\geq 2$ for all indices $j=1,2,\dots,k_i$, $i=1,2,\dots,n$, and ${\rm rad}(n_{j+1}^i)$ divides ${\rm rad}(n_{j}^i)$ for all indices $j=1,2,\dots,k_i-1$, $i=1,2,\dots,n$.
\end{theorem}

Unfortunately, the necessary condition introduced in Theorem~\ref{neccondtree} is not a sufficient condition. The following statement helps to construct an example of a tree which satisfies the conclusion of Theorem~\ref{neccondtree}, but which is not an orbit series tree of any finite quandle from $t\mathcal{OS}$.
\begin{lemma}\label{alotofbadquandles} Let $Q$ be a finite quandle from $t\mathcal{OS}$, and let $P$ be an orbit of $Q$ such that all other orbits of $Q$ are singletons. Then $P$ is a trivial quandle.
\end{lemma}
\begin{proof} Let $P$ be the orbit from the formulation of the theorem. If $a\notin P$, then $\{a\}$ forms a singleton orbit of $Q$. Therefore for all $b\in Q$ we have $L_b(a)=a$, and from equality (\ref{conjugation rule}) we have $L_bL_aL_b^{-1}=L_a$, hence, $L_a$ belongs to the center of ${\rm Inn}(Q)$.

Since $P$ is an orbit of $Q$, every inner automorphism of $Q$ induces an automorphism of $P$. Denote by $G={\rm Inn}(Q)|_P$, $H={\rm Inn}(P)$, $K=\langle L_z|_P ~|~ z\notin P\rangle$. Since  for every $a\notin P$ the automorphism $L_a$ belongs to the center of ${\rm Inn}(Q)$, the group $G$ can be expressed as the product $G=HK$.

Let $a$ be an element from $P$. Then $P={\rm Orb}(a,Q)=\{\varphi(a)~|~\varphi\in G\}$. Therefore for every $t\in P$ we have
$$L_t=L_{\varphi(a)}=\varphi L_a\varphi^{-1}.$$
Hence, since $K=\langle L_z|_P ~|~ z\notin P\rangle$ consists of automorphisms which commute with $L_a$, we have
\begin{equation}\label{unitaut}\{L_t~|~t\in P\}=L_a^G=L_a^{HK}=L_a^H,\end{equation}
and $H={\rm Inn}(P)=\langle L_t~|~t\in P \rangle=\langle L_a^H\rangle$.

Since $H$ is a subgroup of $G$, and by Lemma~\ref{nilpinaut} the group $G$ is nilpotent, the group $H$ is also nilpotent. Therefore the derived subgroup $[H,H]$ belongs to the Frattini subgroup $\Phi(H)$. Since $H=\langle L_a^H\rangle$ is generated by $L_a$ modulo $[H,H]$, and $[H,H]\leq \Phi(H)$, we have $H = \langle L_a\rangle$. Therefore from equality (\ref{unitaut}) we have $\{L_t~|~t\in P\}=\{L_a\}$, i.~e. $L_t|_P=L_a|_P$ for all $t\in P$. Since $L_t(t)=t$, we have $L_a(t)=t$ for all $t\in P$, therefore $L_a|_P=id$, and $P$ is trivial.
\end{proof}
 Using Lemma~\ref{alotofbadquandles} one can construct a lot of examples of trees which are not realizable as orbit series trees of finite quandles from $t\mathcal{OS}$. The minimal possible example is given in the following statement.
\begin{proposition}\label{contexxxxxxx}Let $\Gamma$ be the rooted tree depicted on the figure below. Then $\Gamma$ cannot be the orbit series tree of a finite quandle from $t\mathcal{OS}$.
\begin{figure}[H]
\begin{center}
\includegraphics[height=24mm]{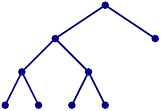}
\caption{The tree which is not realizable as on orbit series tree of a finite quandle from $t\mathcal{OS}$.}
\end{center}
\end{figure}
\end{proposition}

\section{Sufficient conditions for a rooted tree to be an orbit series tree of a finite quandle from $t\mathcal{OS}$}

In this section we formulate sufficient conditions  for a rooted tree to be an orbit series tree of a finite quandle from $t\mathcal{OS}$ which is similar to the necessary conditions given by Theorem~\ref{neccondtree}.

\begin{lemma}\label{realizable} Let $k\geq 1, n\geq 2$ be positive integers, and for $i=1,2,\dots,n$ the level-regular trees
\[
\Gamma_i=\Gamma(n^i_1,n^i_2,\allowbreak\dots,n^{i}_{k-1}),
\]
be such that $n^i_1, n_2^i,\dots,n_{k-1}^i\geq 2$, and $n_{j+1}^i$ divides $n_j^t$ for all $j=1,2,\dots,k-1$, $i,t=1,2,\dots,n$. Then the tree $\Gamma=\#(x,\Gamma_1,\Gamma_2,\dots,\Gamma_n)$ is an orbit series tree of some quandle from $t\mathcal{OS}$. 
\end{lemma}
\begin{proof}Since for all $i=1,2,\dots,n$ the height of $\Gamma_i$ is equal to $k-1$, the height of $\Gamma$ is equal to $k$. The tree $\Gamma$ has the following form.
\begin{figure}[H]
    \begin{center}
        \includegraphics[height=50mm]{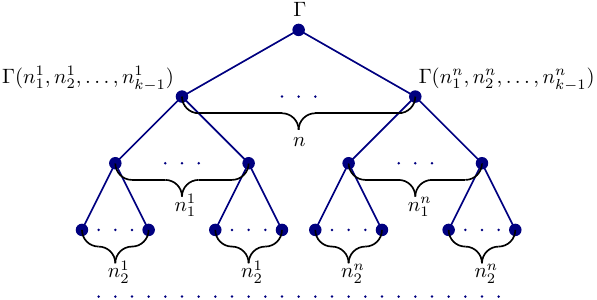}
        \caption{The tree $\Gamma$ of height $k$.}
        \label{nlevelregular}
    \end{center}
\end{figure}

Let us construct a quandle $Q$ whose orbit series tree is isomorphic to $\Gamma$. Consider the set
\[
Q = \{(a_0,a_1,\dots, a_{k-1}) \mid 1\leq a_0<n,\ 0\leq a_i<n^{a_0}_i,\ i=1,2,\dots,k-1\}
\]
and define a binary operation $\triangleright$ on $Q$ by the rule
\begin{align*}
&(a_0,a_1,\dots,a_{k-1})\triangleright
(b_0,b_1,\dots,b_{k-1})=
(b_0,b_1+a_0-b_0,b_2+a_1-b_1,b_3+a_2-b_2,\dots),
\end{align*}
where computations in each component except the first are performed modulo $n^{b_0}_i$ for $i=1,\dots,k-1$. From the condition that $n_{j+1}^i$ divides $n_j^t$ for all $j=1,2,\dots,k-1$, $i,t=1,2,\dots,n$ it follows that $\triangleright$ is well defined.  Let us prove that that the structure $(Q,\triangleright)$ satisfies the quandle axioms.

It follows directly from the definition of the operation that
\[
(a_0,a_1,\dots,a_{k-1})\triangleright
(a_0,a_1,\dots,a_{k-1})
=
(a_0,a_1,\dots,a_{k-1})
\]
for every $(a_0,a_1,\dots,a_{k-1})\in Q$. Hence, the first quandle axiom is satisfied.

For an arbitrary element $(c_0,c_1,\dots,c_{k-1})\in Q$, consider the map
\[
L_{(c_0,c_1,\dots,c_{k-1})}:Q\to Q
\]
defined by
\[
L_{(c_0,c_1,\dots,c_{k-1})}
((a_0,a_1,\dots,a_{k-1}))
=
(c_0,c_1,\dots,c_{k-1})\triangleright
(a_0,a_1,\dots,a_{k-1}).
\]
Suppose that
\[
L_{(c_0,c_1,\dots,c_{k-1})}
((a_0,a_1,\dots,a_{k-1}))
=
L_{(c_0,c_1,\dots,c_{k-1})}
((b_0,b_1,\dots,b_{k-1})).
\]
Then
$$
(a_0,a_1+c_0-a_0,a_2+c_1-a_1,a_3+c_2-a_2,\dots)=(b_0,b_1+c_0-b_0,b_2+c_1-b_1,b_3+c_2-b_2,\dots).$$
Comparing the corresponding components successively, we obtain 
\begin{align}
\label{eq1}a_0&=b_0,\\ 
\label{eq2}a_1+c_0-a_0&=b_1+c_0-b_0,\\ 
\label{eq3}a_2+c_1-a_1&=b_2+c_1-b_1,\\ 
\nonumber&\dots
\end{align} 
From (\ref{eq1}) we have $a_0=b_0$. From (\ref{eq2}) we have $a_1=b_1 ({\rm mod}~n_1^{b_0})$, therefore, from the fact that $n_{j+1}^i$ divides $n_j^t$ for all $j=1,2,\dots,k-1$, $i,t=1,2,\dots,n$, we have  $a_1=b_1 ({\rm mod}~n_2^{b_0})$. From this fact and (\ref{eq3}) we have $a_2=b_2 ({\rm mod}~n_2^{b_0})$, therefore, from the fact that $n_{j+1}^i$ divides $n_j^t$ for all indices $j=1,2,\dots,k-1$, $i,t=1,2,\dots,n$, we have  $a_2=b_2 ({\rm mod}~n_3^{b_0})$.  Continuing in the same way we conclude that $a_i=b_i ({\rm mod}~n_i^{b_0})$ for all $i=1,2,\dots,k-1$. 
Therefore,
\[
(a_0,a_1,\dots,a_{k-1})
=
(b_0,b_1,\dots,b_{k-1}),
\]
so the map $L_{(c_0,c_1,\dots,c_{k-1})}$ is injective. Since $Q$ is finite, this map is bijective. Thus, the second quandle axiom is satisfied.

We now verify the third quandle axiom. Let
\[
a=(a_0,a_1,\dots,a_{k-1}), 
b=(b_0,b_1,\dots,b_{k-1}), 
c=(c_0,c_1,\dots,c_{k-1})\in Q.
\]
Then
\begin{align*}
a\triangleright(b\triangleright c)&=(a_0,a_1,\dots,a_{k-1})\triangleright
((b_0,b_1,\dots,b_{k-1})\triangleright
(c_0,c_1,\dots,c_{k-1}))\\
&=(a_0,a_1,\dots,a_{k-1})\triangleright(c_0,c_1+b_0-c_0,c_2+b_1-c_1,c_3+b_2-c_2,\dots)\\
&=(c_0, c_1+b_0+a_0-2c_0, c_2+b_1+a_1-2c_1-b_0+c_0, c_3+b_2+a_2-2c_2-b_1+c_1,\dots)\\
(a\triangleright b)\triangleright(a\triangleright c)&=((a_0,a_1,\dots,a_{k-1})\triangleright
(b_0,b_1,\dots,b_{k-1}))\triangleright((a_0,a_1,\dots,a_{k-1})\triangleright
(c_0,c_1,\dots,c_{k-1}))\\
&= (b_0,b_1+a_0-b_0,b_2+a_1-b_1,b_3+a_2-b_2,\dots)\triangleright \\
&~~~~~~~~~~~~~~~~~~~~~~~~~~~~~~~~~~~~~~~~~~~~~~~~\triangleright (c_0,c_1+a_0-c_0,c_2+a_1-c_1,c_3+a_2-c_2,\dots)\\
&=(c_0,c_1+b_0+a_0-2c_0,c_2+b_1+a_1-2c_1-b_0+c_0,c_3+b_2+a_2-2c_2-b_1+c_1,\dots)
\end{align*}
Therefore, the third quandle axiom is satisfied, and $Q$ is a quandle.

Let us describe the orbit series tree of the quandle $Q$. By the definition of $\triangleright$, the quandle $Q$ decomposes into $n$ orbits $P_1,P_2,\dots,P_{n}$, where 
\[
P_t
=
\{(t,a_1,\dots,a_{k-1})\mid
0\leq a_i<n^k_i\}.
\]
Again by the definition of $\triangleright$ every orbit $P_t$ decomposes into $n^t_1$ orbits. Each of these orbits decomposes into $n^t_2$ orbits, and so on, until we obtain trivial quandles consisting of $n^t_{k-1}$ elements. Therefore, the orbit series tree of the quandle $Q$ is exactly $\Gamma$. 
\end{proof}
The sufficient condition given in Lemma~\ref{realizable} is much stronger than the necessary condition given in Theorem~\ref{neccondtree}. First, Lemma~\ref{realizable} requires that all the trees $\Gamma_1,\Gamma_2,\dots,\Gamma_n$ have the same height $k-1$. Second, the condition ${\rm rad}(n_{j+1}^i)$ divides ${\rm rad}(n_{j}^i)$ for all indices $j=1,2,\dots,k_i-1$, $i=1,2,\dots,n$ from Theorem~\ref{neccondtree} is changed by the stronger condition $n_{j+1}^i$ divides $n_{j}^t$ for all indices $j=1,2,\dots,k-1$, $i,t=1,2,\dots,n$ from Lemma~\ref{realizable}. In the following statement, we significantly weaken the requirement that all trees have the same height. Instead of this condition we require that each number among $h(\Gamma_1),h(\Gamma_2),\dots,h(\Gamma_n)$ appears at least twice.
\begin{theorem}\label{sufcon}Let $n\geq 2$, and $\Gamma_1,\Gamma_2,\dots,\Gamma_n$ be level-regular trees such that
\begin{enumerate}
\item $\Gamma_i=\Gamma(n_{1}^i,n_{2}^i,\dots,n_{k_i}^i)$ and $n_{j}^i\geq 2$ for all indices $j=1,2,\dots,k_i$, $i=1,2,\dots,n$;
\item if $k_i=k_t$ (i.~e. the height of $\Gamma_i$ is equal to the height of $\Gamma_t$), then $n_{j+1}^i$ divides $n_{j}^t$ for all indices $j=1,2,\dots,k_i-1$.
\end{enumerate}
Let $\Gamma=\#(x,\Gamma_1,\Gamma_2,\dots,\Gamma_n)$. If for every $1\leq i\leq n$ there exists $1\leq t\neq i\leq n$ such that $h(\Gamma_i)=h(\Gamma_t)$, then $\Gamma$ is an orbit series tree of some quandle $Q\in t\mathcal{OS}$. 
\begin{proof} Since for an arbitrary quandle $P$ and the trivial quandle $T_1$ we have the equality 
$$\Gamma(P\sqcup T_1\sqcup T_1\sqcup\dots\sqcup T_1)=\#(x,\Gamma(P),\Gamma(),\Gamma(),\dots,\Gamma()),$$
we can assume that among $\Gamma_1,\Gamma_2,\dots,\Gamma_n$ there are no trees of height $0$. Otherwise we exclude the trees of height $0$ from the list  $\Gamma_1,\Gamma_2,\dots,\Gamma_n$, then construct a quandle $P$ for the remaining trees, and then construct the necessary quandle $Q$ as $Q=Q\sqcup T_1\sqcup T_1\sqcup\dots\sqcup T_1$, where the number of quandles $T_1$ is the same as the number of trees of height $0$ among $\Gamma_1,\Gamma_2,\dots,\Gamma_n$.

Denote by $H=\{h(\Gamma_1), h(\Gamma_2),\dots,h(\Gamma_n)\}$, and let $h\in H$. By the condition of the theorem for $h\in H$ the set $\{\Gamma_i~|~h(\Gamma_i)=h\}$ contains at least two trees. Therefore, from Lemma~\ref{realizable} it follows that the tree $\Gamma_h=\#(x,\{\Gamma_i~|~h(\Gamma_i)=h\})$ is an orbit series tree of appropriate quandle $Q_h$.

It is clear that the tree $\Gamma$ can be expressed in the form 
$$\Gamma=\#(x,\Gamma_1,\Gamma_2,\dots,\Gamma_n)=\#(\{\Gamma_h~|~h\in H\}).$$
Since there are no trees of height $0$ among $\Gamma_1,\Gamma_2,\dots,\Gamma_n$, we always have $h\geq1$, and all the quandles $Q_h$ are disconnected. Therefore, by Lemma~\ref{union tree} the tree $\Gamma=\#(\{\Gamma_h~|~h\in H\})$ is the orbit series tree of the quandle $\sqcup_{h\in H}Q_h$.
\end{proof}
\end{theorem}

The following lemma gives much easier sufficient condition for a finite rooted tree $\Gamma$ with $h(\Gamma)\leq 2$ to be the orbit series tree of a finite quandle from $t\mathcal{OS}$.  
\begin{lemma}\label{hg<2}Let $\Gamma$ be a rooted tree such that $h(\Gamma)\leq 2$, and each non-leaf vertex has at least $2$ children. Then $\Gamma=\Gamma(Q)$ for appropriate finite quandle $Q\in t\mathcal{OS}$.
\end{lemma}
\begin{proof}If $h(\Gamma)$ is equal to zero or one, then $\Gamma= \Gamma(T_n)$ for appropriate $n\in \mathbb{N}$. Let us consider the case when $h(\Gamma)=2$. In this case $\Gamma$ has the form depicted in Figure~\ref{2level2}.
\begin{figure}[H]
\begin{center}
\includegraphics[height=30mm]{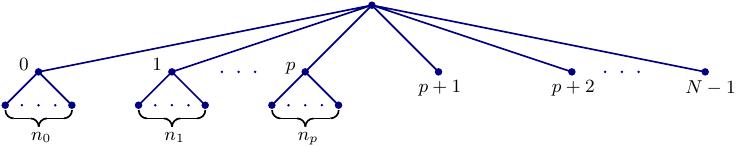}
\caption{The rooted tree $\Gamma$ with $h(\Gamma)=2$.}
\label{2level2}
\end{center}
\end{figure}

Set $n_{p+1}=n_{p+2}=\dots=n_{N-1}=1$ and consider the set
\[
X = \{x^k_i \mid k = 0,1,\dots,N-1,\ i = 0,1,\dots,n_k-1\}.
\]
Define the binary operation $\triangleright$ on $X$ by the rules
\begin{align*}
x^k_j \triangleright x^k_i &= x^k_i,\\
x^l_s \triangleright x^k_i &= x^k_{i+1~({\rm mod}~n_k)},
\end{align*}
where $l,k=0,1,\dots,N-1$, $l\neq k$, $j,i=0,1,\dots,n_k-1$, and $s=0,1,\dots,n_l-1$. Let us prove that the structure $Q=(X,\triangleright)$ satisfies the quandle axioms.

Directly from the definition of the operation $\triangleright$ it follows that
\[
x^k_i\triangleright x^k_i=x^k_i
\]
for every $x^k_i\in X$. Hence, the first quandle axiom is satisfied.

For an arbitrary element $x=x_i^k\in X$, consider the map
\(
L_x:X\to X
\)
defined by
\(
L_x(y)=x\triangleright y.
\)
If $x=x_i^k$, then $L_x$ acts as the identity on
\(
X^k=\{x_0^k,x_1^k,\dots,x_{n_k-1}^k\}
\)
and as a cyclic permutation on each set
\(X^l=\{x_0^l,x_1^l,\dots,x_{n_l-1}^l\}\), where \(l\neq k.\)
Since
\(
X=X^0\sqcup X^1\sqcup\dots\sqcup X^{N-1},
\)
and $L_x$ is a bijection on each of the sets $X^0,X^1,\dots,X^{N-1}$, it is a bijection on $X$. Therefore, the second quandle axiom is satisfied.

We now verify the third quandle axiom. Let $x=x_r^l$. We show that $L_x$ preserves the operation $\triangleright$, which is equivalent to the third quandle axiom.
\begin{align*}
L_{x}(x^l_j \triangleright x^l_i) &= x^l_i
= L_{x}(x^l_j) \triangleright L_{x}(x^l_j),&&\\
L_{x}(x^k_j \triangleright x^l_i) &= x^l_{i+1~({\rm mod}~n_l)}
= L_{x}(x^k_j) \triangleright L_{x}(x^l_i),&&k\neq l,\\
L_{x}(x^k_j \triangleright x^k_i) &= x^k_{i+1~({\rm mod}~n_k)}
= L_{x}(x_j^k) \triangleright L_{x}(x^k_i),&&k\neq l,\\
L_{x}(x^m_j \triangleright x^k_i) &= x^k_{i+2~({\rm mod}~n_k)}
= L_{x}(x^m_j) \triangleright L_{x}(x^k_i),&&k\neq m,l.
\end{align*}
Therefore, the third quandle axiom is satisfied, and $Q=(X,\triangleright)$ is a quandle.

We now determine the orbit series tree $\Gamma(Q)$. By the definition of the operation $\triangleright$, the quandle $Q$ decomposes into $N$ orbits
\[
X^0,X^1,\dots,X^{N-1},
\]
where
\[
X^k=\{x_0^k,x_1^k,\dots,x_{n_k-1}^k\}.
\]
Thus, the orbit series tree has $N$ vertices at level $1$. For $k=0,1,\dots,N-1$, the orbit $X^k$ is a trivial quandle with $n_k$ elements, where
\(
n_{p+1}=n_{p+2}=\dots=n_{N-1}=1.
\)
Therefore, the orbit series tree of the quandle $Q$ has the following form, which coincides with the tree $\Gamma$.
\begin{figure}[H]
    \begin{center}
        \includegraphics[height=35mm]{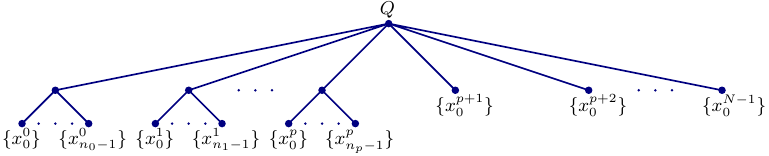}
        \caption{The orbit series tree $\Gamma(Q)$.}
        \label{theoremQ}
    \end{center}
\end{figure}
The lemma is proved.
\end{proof}

\section{Necessary and sufficient conditions for a rooted tree to be an orbit series tree of a finite quandle from $t\mathcal{OS}$}
Theorem~\ref{neccondtree} and Lemma~\ref{hg<2} together give the following necessary and sufficient condition for a finite tree $\Gamma$ with $h(\Gamma)\leq2$ to be an orbit series tree of a finite quandle from $t\mathcal{OS}$.
\begin{proposition}Let $\Gamma$ be a finite rooted tree with $h(\Gamma)\leq2$. Then $\Gamma$ is realizable as an orbit series tree of some quandle from $t\mathcal{OS}$ if and only if each non-leaf vertex of $\Gamma$ has at least $2$ children. 
\end{proposition}

In general it is quite difficult to formulate necessary and sufficient conditions for a finite rooted tree to be an orbit series tree of a finite quandle from $t\mathcal{OS}$. In this section we formulate such a condition in terms of actions of groups on trees. 

Let $\Gamma$ be a finite rooted tree. For a vertex $v$ of $\Gamma$ denote by $X_v$ the set of descendant leaves of $v$. Denote by ${\rm Aut}_0(\Gamma)$ the group of rooted-tree automorphisms that fix all the children of the root. The following statement gives the necessary and sufficient conditions for a finite rooted tree to be an orbit series tree of a finite quandle from $t\mathcal{OS}$.

\begin{theorem}\label{necsugcon}Let $\Gamma$ be a finite rooted tree with the set of leaves $X$, $v_1,v_2,\dots,v_n$ be the children of the root of $\Gamma$, and $X_i=X_{v_i}$ for $i=1,2,\dots,n$.  Then $\Gamma=\Gamma(Q)$ for some finite quandle $Q\in t\mathcal{OS}$ if and only if there exists a nilpotent subgroup $G\leq {\rm Aut}_0(\Gamma)$, leaves $x_i\in X_i$ and elements $\psi_i\in Z({\rm Stab}_G(x_i))$ such that
\begin{itemize}
\item[(i)] for each $i=1,2,\dots,n$ the group $G$ acts transitively on $X_i$;
\item[(ii)] the elements $\varphi \psi_i\varphi^{-1}$ for all $i=1,2,\dots,n$, $\varphi\in G$ generate $G$;
\item[(iii)] for every internal vertex $v$ of $\Gamma$ the orbits of $X_v$ under the action of $H_v=\langle \lambda_x~|~x\in X_v\rangle$ are exactly the sets $X_w$, where $w$ ranges over the children of $v$. Here for $x=\varphi(x_i)\in X_i$ we define by $\lambda_x=\varphi \psi_i\varphi^{-1}$ (since  $\psi_i\in Z({\rm Stab}_G(x_i))$, the element $\lambda_x$ is well defined) .
\end{itemize}
\end{theorem}
\begin{proof}First, let us prove that the formulated conditions are necessary. Let $\Gamma=\Gamma(Q)$, where $Q\in t\mathcal{OS}$ is a finite quandle. Since $Q\in t\mathcal{OS}$, the leaves of $\Gamma$ are identified with the elements of $Q$. Hence, we can consider $X=Q$. In this case $X_1,X_2,\dots,X_n$ are the orbits of $Q$. Every automorphism of $Q$ induces an automorphism of $\Gamma$, hence we can consider automorphisms of $Q$ as automorphisms of $\Gamma$. Let $G={\rm Inn}(Q)$. By Lemma~\ref{nilpinaut} this group is nilpotent. Since every automorphism from $G$ fixes every $X_1,X_2,\dots,X_r$ as a set, it induces an automorphism of $\Gamma$ which fixes all the children of the root of $\Gamma$, hence, $G\leq {\rm Aut}_0(\Gamma)$. For $i=1,2,\dots,n$ fix an element $x_i\in X_i$, and denote by $\psi_i=L_{x_i}$. Since $L_{x_i}(x_i)=x_i$ we have $\psi_i\in {\rm Stab}_G(x_i)$. From formula~(\ref{conjugation rule}) for all $\varphi\in {\rm Stab}_G(x_i)$ we have $\varphi \psi_i\varphi^{-1}=\varphi L_{x_i}\varphi^{-1}=L_{\varphi(x_i)}=L_{x_i}=\psi_i$, therefore $\psi_i\in Z({\rm Stab}_G(x_i))$. Let us prove that in this notations conditions (i), (ii), (iii) hold.

Since $X_i$ is an orbit of $Q$, the group $G$ acts transitively on $X_i$, and condition (i) holds.  

By the definition, the group $G$ is generated by the elements $L_x$ for $x\in Q$. Since $Q$ is the disjoin union of orbits, we have $x\in {\rm Orb}(x_i,Q)=X_i$ for appropriate $i$. Hence, $x=\varphi(x_i)$ for some $\varphi\in G$. From formula~(\ref{conjugation rule}) it follows that $L_x=L_{\varphi(x_i)}=\varphi L_{x_i}\varphi^{-1}=\varphi \psi_i\varphi^{-1}$, hence, $G$ is generated by the elements $\varphi \psi_i\varphi^{-1}$ for all $i=1,2,\dots,n$, $g\in G$, and condition (ii) holds.

Let $v$ be an internal vertex of $\Gamma$. Then $X_v$ is a subquandle of $Q$, which appears as an element of some orbit series in $Q$. The orbits of $X_v$ are the sets $X_w$, where $w$ ranges over the children of $v$. On the other side, the orbits of $X_v$ are the orbits of the action of the group $G_v=\langle L_x~|~x\in X_v\rangle$. Since $Q$ is the disjoint union of orbits, for every $x\in X_v$ we have $x\in {\rm Orb}(x_i,Q)=X_i$ for appropriate $i$. Hence, $x=\varphi(x_i)$ for some $\varphi\in G$. From formula~(\ref{conjugation rule}) it follows that $L_x=L_{\varphi(x_i)}=\varphi L_{x_i}\varphi^{-1}=\varphi \psi_i\varphi^{-1}=\lambda_x$, hence, 
$$G_v=\langle \lambda_x~|~x\in X_v\rangle=H_v,$$ 
and condition (iii) holds. 

Now let us prove that conditions (i), (ii), (iii) are sufficient. Let $\Gamma$  be a tree, where the specified conditions hold. On the set $X$ define the operation $\triangleright$ by the rule $x\triangleright y=\lambda_x(y)$ for $x,y\in X$ and let us prove that $Q=(X,\triangleright)$ is a quandle.

Let $x\in X$. Since $X$ is the disjoint union of $X_1,X_2,\dots,X_n$, and $G$ acts transitively on each $X_i$, there exists $\varphi\in G$ such that $x=\varphi(x_i)$. Then 
$$x\triangleright x=\lambda_x(x)=\varphi \psi_i\varphi^{-1}(x)=\varphi \psi_i(x_i)=\varphi(x_i)=x,$$
and the first quandle axiom holds. 

Since for all $x\in X$ the maps $\lambda_x$ are automorphisms of $\Gamma$, and every automorphism maps the set of leaves to itself, and all the maps $\lambda_x$ are bijections. Hence the left multiplication in  $Q=(X,\triangleright)$ is a bijection, and the second quandle axiom holds.

If $x,y\in Q$, and $y=\varphi(x_i)$ for $\varphi\in G$, then $x\triangleright y=\lambda_x(y)=\lambda_x\varphi(x_i)$. Hence, $\lambda_{x\triangleright y}=\lambda_x\varphi\psi_i\varphi^{-1}\lambda_x^{-1}$.  From this equality for $x,y,z\in Q$ such that $y=\varphi(x_i)$ we have
\begin{align*}
x\triangleright (y\triangleright z)&=x\triangleright \lambda_y(z)=\lambda_x\lambda_y(z)=\lambda_x\varphi\psi_i\varphi^{-1}(z),\\
(x\triangleright y)\triangleright (x\triangleright z)&=(x\triangleright y)\triangleright\lambda_x(z)=\lambda_{x\triangleright y}\lambda_x(z)=\lambda_x\varphi\psi_i\varphi^{-1}\lambda_x^{-1}\lambda_x(z)=\lambda_x\varphi\psi_i\varphi^{-1}(z),
\end{align*}
therefore, the third quandle axiom holds, and $Q=(X,\triangleright)$ is a quandle. From the definition of the operation $\triangleright$ it follows, that the group ${\rm Inn}(Q)=\langle L_x~|~x\in X\rangle=\langle\lambda_x~|~x\in X\rangle$ coincides with $G$.

Let us prove that $\Gamma\simeq \Gamma(Q)$. From condition (iii) it follows that for the vertex $v$ of $\Gamma$ the set $X_v$ is a subquandle of $\Gamma(Q)$ which has orbits $X_w$, where $w$ ranges over the children of $v$. Therefore the map $v\to X_v$ which maps the vertex $v$ of $\Gamma$ to the vertex $X_v$ of $\Gamma(Q)$ gives an isomorphism from $\Gamma$ to $\Gamma(Q)$ (remember that the vertices of $\Gamma(Q)$ are labelled by subquandles of $Q$). The statement is proved.
\end{proof}
It is much more difficult to check the necessary and sufficient condition given by Theorem~\ref{necsugcon} than the necessary condition given by Theorem~\ref{neccondtree} or the sufficient condition given by Theorem~\ref{sufcon}. However, the criterion given by Theorem~\ref{necsugcon} is finite, since the group $G$ is sought inside the finite group ${\rm Aut}_0(\Gamma)$, and all other
conditions are finite group calculations. 

\section{Quandles which are recognizable by their orbit series trees in $t\mathcal{OS}$}
Let $\mathcal{A}$  be a class of quandles. We say that a quandle $Q\in \mathcal{A}$ is recognizable by its orbit series tree in the class $\mathcal{A}$ if for a quandle $P\in \mathcal{A}$, the condition $\Gamma(P)=\Gamma(Q)$ implies that $P\simeq Q$.

From Example~\ref{orbit of product quandles} it follows that for an arbitrary quandle $Q$ and an arbitrary connected quandle $P$  we have ${\rm Orb}((x,y),Q\times P)={\rm Orb}(x,Q)\times P$. From this equality and the definition of the orbit series tree it follows that if $P$ is a connected quandle, then for every quandle $Q$ we have $\Gamma(Q\times P)=\Gamma(Q)$. Hence, there are no quandles which are recognizable by its orbit series tree in the class of all quandles, and the class $\mathcal{A}$ in the definition of recognizable quandles should be a proper subclass of the class of all quandles. In this section we study quandles which are recognizable by its orbit series tree in the class $t\mathcal{OS}$. The following statement gives examples of such quandles.
\begin{proposition}\label{theguyswhoisrecog}Quandles $T_n$, $T_{m,n}$ are recognizable by their orbit series trees in the class $t\mathcal{OS}$.
\end{proposition}
\begin{proof}Let us prove that $T_n$ is recognizable by its orbit series tree in the class $t\mathcal{OS}$. Let $Q\in t\mathcal{OS}$ be such that $\Gamma(Q)= \Gamma{(T_n})$. If $n=1$, then $\Gamma(Q)$ is a one-vertex tree, hence $Q$ has only one element, and $Q\simeq T_1$. If $n\geq 2$, then the orbit series tree of $Q$ is as on Figure~\ref{trivialtree}.
\begin{figure}[H]
\begin{center}
\includegraphics[height=16mm]{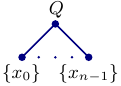}
\caption{The orbit series tree $\Gamma(Q)\simeq\Gamma(T_n)$.}
\label{trivialtree}
\end{center}
\end{figure}

Since $Q\in t\mathcal{OS}$, the leaves of $\Gamma(Q)$ correspond to the elements of $Q$. Denote the elements of $Q$ by $x_0,x_2,\dots,x_{n-1}$. From Figure~\ref{trivialtree} we see that each element ${x_i}$ forms a singleton orbit of $Q$, therefore, for all $j=0,1,\dots,n-1$ we have $x_j\triangleright x_i=x_i$, i.~e. $Q$ is the trivial quandle $T_n$ on $n$ elements. Hence, $T_n$ is recognizable by its orbit series tree in the class $t\mathcal{OS}$.

Let us prove that $T_{m,n}$ is recognizable by its orbit series tree in the class $t\mathcal{OS}$. Let $Q\in t\mathcal{OS}$ be such that $\Gamma(Q)= \Gamma{(T_{m,n}})$. If $m=n=1$, then $T_{m,n}\simeq T_2$, and the statement is already proved, hence, without loss of generality we can assume that $m\neq 1$. Then the orbit series tree of $Q$ is as on Figure~\ref{tmntree}, where the tree on the left is $\Gamma(T_{m,1})$, and the tree on the right is $\Gamma(T_{m,n})$ for $n\neq 1$.
\begin{figure}[H]
\begin{center}
\includegraphics[height=24mm]{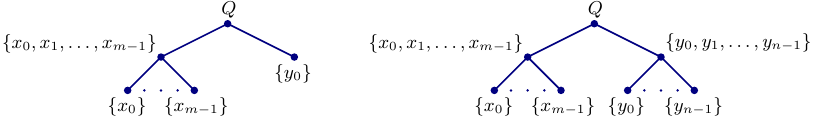}
\caption{The orbit series tree $\Gamma(Q)=\Gamma(T_{m,n})$: the case $n=1$ is on the left, the case $n\neq 1$ is on the right.}
\label{tmntree}
\end{center}
\end{figure}
Since $Q\in t\mathcal{OS}$, the leaves of $\Gamma(Q)$ correspond to the elements of $Q$. Denote the elements of $Q$ by $x_0,x_2,\dots,x_{m-1}, y_0,y_1,\dots,y_{n-1}$ like it is depicted on Figure~\ref{tmntree}. In both cases (taking $n=1$ for the graph shown on the left), the quandle $Q$ is defined on the set $X\sqcup Y$, where
\begin{align*}
X = \{x_0,\dots, x_{m-1}\},&& Y=\{y_0, \dots, y_{n-1} \}.
\end{align*}

Consider the subsets $X$ and $Y$ as subquandles of $Q$. By the definition of the orbit series tree, we have  $\Gamma(X)=\Gamma(T_m)$, $\Gamma(Y)=\Gamma(T_n)$, and by the proved case we conclude that $X, Y$ are trivial quandles. Therefore,
\begin{align*}
x_j \triangleright x_i = x_i,&&y_k \triangleright y_s = y_s,\end{align*}
for all $i,j = 0,1, \dots m-1$, $k, s = 0,1, \dots, n-1$.

Since all elements of $X$ belong to the same orbit of $Q$, for every element $x_i \in X$, there exists some $y_k$ such that
\begin{align*}
y_k \triangleright x_i = x_j,
\end{align*}
where $x_j \in X$ and $x_j \neq x_i$. Consider any automorphism $L \in \langle L_x \mid x \in X\rangle$. Applying $L$ to the equality $y_k \triangleright x_i = x_j$, we obtain $L(y_k \triangleright x_i) = L(x_j)$, which implies

$$
x_j=L(x_j)=L(y_k\triangleright x_i)=L(y_k) \triangleright L(x_i) = L(y_k)\triangleright x_i.
$$

Since all elements of the set $Y$ lie in the same orbit, by considering all possible automorphisms $L \in \langle L_x \mid x \in X\rangle$, we conclude that
\begin{align*}
y \triangleright x_i = x_j,
\end{align*}
for every $y\in Y$.

Fix an element $x_{i_0} \in X$ and suppose that $y \triangleright x_{i_0} = x_{i_1}$. For a positive integer $r$, let $x_{i_r}$ denote the element
$$\underbrace{y \triangleright (\dots \triangleright (y\triangleright (y}_r \triangleright x_{i_0}))\dots) = x_{i_r}.$$
Since the orbit of the element $x_{i_0}$ coincides with $X$, the elements $x_{i_0}, x_{i_1}, \dots x_{i_{m-1}}$ are pairwise distinct. Therefore, after relabeling the elements of the set $X$, we may assume that
$$
y \triangleright x_i = x_{i+1~({\rm mod}~m)},
$$
for every $i =0,1, \dots, m-1$. Since the argument is symmetric under interchanging the roles of the sets $X$ and $Y$, we similarly obtain
$$
x \triangleright y_i = y_{i+1~({\rm mod}~n)},
$$
for every $i =0,1,  \dots, n-1$. Thus, the quandle $Q$ is isomorphic to the quandle $T_{m,n}$, and $T_{m,n}$ is recognizable by its orbit series tree in the class $t\mathcal{OS}$.
\end{proof}

Let $Q$ be a quandle. The enveloping group of the quandle $Q$ is the group $G(Q)$ defined by the following generators and relations
\[G(Q)=\langle\{e_x~|~x\in Q\}~|~e_{x\triangleright y}=e_xe_ye_x^{-1}~\text{for all}~x,y\in Q\rangle.\]
The enveloping group of a quandle is a strong invariant of the quandle. In particular, if $Q=Q(K)$ is the fundamental quandle of a knot $K\subset \mathbb{R}^3$, then the enveloping group $G(Q)$ coincides with $\pi_1(\mathbb{R}^3\setminus K)$, the fundamental group of the complement of the knot $K$ in $\mathbb{R}^3$. The fundamental group $\pi_1(\mathbb{R}^3\setminus K)$ is one of the first strong invariants in knot theory.

It was shown in \cite[Theorem 3.3]{BarNas} that the enveloping group of the quandle $T_{m,n}$ has the following presentation in terms of generators and relations.
\[G(T_{m,n})=\langle x,y~|~[[x,y],x]=[[x,y],y]=[x,y]^{{\rm gcd}(m,n)}=1\rangle.\]
It follows from this statement that the quandle $T_{m,n}$ is not recognizable by its enveloping group in the class $t\mathcal{OS}$. For example, both $T_{2,3}$ and $T_{4,1}$ belong to $t\mathcal{OS}$ and have $\mathbb{Z}^2$ as an enveloping group. At the same time, it follows from Proposition~\ref{theguyswhoisrecog} that the quandle $T_{m,n}$ is recognizable by its orbit series tree in $t\mathcal{OS}$. Thus, for some quandles, the invariant $\Gamma(Q)$ performs better than such a powerful invariant as the enveloping group.

Proposition~\ref{theguyswhoisrecog} gives examples of finite quandles which are recognizable by their orbit series trees in the class $t\mathcal{OS}$. On the way to find other quandles from $t\mathcal{OS}$ which are recognizable by their orbit series trees we have obtained the following result.
\begin{theorem}\label{theorem about recognizablity}Let $Q$ be a finite quandle from $t\mathcal{OS}$ such that $h(\Gamma(Q))\leq 2$. If $Q$ is recognizable by its orbit series tree, then $Q$ is isomorphic either to $T_n$ or to $T_{m,n}$ for appropriate $m,n\in \mathbb{N}$. 
\end{theorem}
\begin{proof} If $h(\Gamma(Q))$ is equal to zero or one, then $\Gamma(Q)\simeq \Gamma(T_n)$ for appropriate $n\in \mathbb{N}$, and by Proposition~\ref{theguyswhoisrecog} we have the isomorphism $Q\simeq T_n$. 

If $h(\Gamma(Q))=2$, then $\Gamma(Q)$ is as on Figure~\ref{theoremQ}. For this tree in Lemma~\ref{hg<2} we found a quandle $Q_1=(X,\triangleright)$ on the set 
\[
X = \{x^k_i \mid k = 0,1,\dots,N-1,\ i = 0,1,\dots,n_k-1\}
\]
with the operation $\triangleright$ given by the rules
\begin{align*}
x^k_j \triangleright x^k_i &= x^k_i,\\
x^l_s \triangleright x^k_i &= x^k_{i+1~({\rm mod}~n_k)},
\end{align*}
where $l,k=0,1,\dots,N-1$, $l\neq k$, $j,i=0,1,\dots,n_k-1$, and $s=0,1,\dots,n_l-1$.

Now let us define another quandle operation on the same set  $X$. Define the binary operation $*$ on $X$ by the following rules 
\begin{align*}
x^{k+1~({\rm mod}~N)}_r * x^k_i &= x^k_{i+1~({\rm mod}~n_k)},&&\\
x^l_s * y^k_i &= x^k_i,&&l\neq k+1~({\rm mod}~N)
\end{align*}
where $l,k=0,1,\dots, N-1$, $i =0,1,\dots, n_k-1$, $r =0,1, \dots, n_{k+1}-1$, $s = 0,1, \dots, n_l-1$. Let us prove that $Q_2=(X,*)$ is a quandle. 

By the definition of the operation $*$, we have
$$
x^k_i * x^k_i = x^k_i
$$
for any $x^k_i \in X$. Thus, the first quandle axiom is satisfied.

For $x\in X$, consider the map $L_{x} : X \to X$ defined by $L_x(y)=x*y$. If $x=x_i^k$, then $L_x$ acts identically on $X^r=\{x_0^r,x_1^r,\dots,x_{n_r-1}^r\}$ for $r\neq k-1~({\rm mod}~N)$ and as a cyclic permutation on the set $X^r=\{x_0^r,x_1^r,\dots,x_{n_r-1}^r\}$ for $r= k-1~({\rm mod}~N)$. Since $X=X^0\sqcup X^1\sqcup \dots\sqcup X^{N-1}$ and the map $L_x$ is a bijection on each of the sets $X^0,X^1,\dots,X^{N-1}$, the map $L_x$ is a bijection on $X$. Therefore, the second quandle axiom is satisfied.

Let us  prove that the third quandle axiom is satisfied. For an arbitrary $l=0,1,\dots,N-1$, let $x^l=x^l_j$ for some $j=0,1,\dots,n_l-1$. Then, for a fixed $x^k_i \in X$ and $l,s\neq k+1~({\rm mod}~N)$, we have
\begin{align*}
x^l * (x^s * x^k_i) &= x^k_i = (x^l * x^s) *(x^l * x^k_i),\\
x^l * (x^{k+1} * x^k_i) &= x^k_{i+1} = (x^l * x^{k+1}) *(x^l * x^k_i),\\
x^{k+1} * (x^s * x^k_i) &= x^k_{i+1} = (x^{k+1} * x^s) *(x^{k+1} * x^k_i),\\
x^{k+1} * (x^{k+1} * x^k_i) &= x^k_{i+2} = (x^{k+1} * x^{k+1}) *(x^{k+1} * x^k_i).
\end{align*}
Therefore, the third quandle axiom holds, and $Q_2=(X,*)$ is a quandle.

Let us determine the orbit series tree $\Gamma(Q_2)$. By the definition of the operation $*$, $Q_2$ decomposes into $N$ orbits $X^0,X^1,\dots,X^{N-1}$, where $X^k=\{x_0^k,x_1^k,\dots,x_{n_k-1}^k\}$. This means that the orbit tree has $N$ vertices at the first level. Moreover, for $k=0,1,\dots,N-1$, the orbit $X^k$ forms a trivial quandle on $n_k$ elements, where $n_{p+1}=n_{p+2}=\dots=n_{N-1}=1$. Therefore, the orbit series tree of the quandle $Q_2$ is the same as $\Gamma(Q)$.

Let us prove that the quandles $Q_1=(X,\triangleleft)$ and $Q_2=(X,*)$ are not isomorphic. By the contrary, suppose that there exists an isomorphism
$
\varphi \colon Q_1 \to Q_2.
$

Consider the element $x_0^0\in Q_1$. The orbit of the element $x_0^0$ in $Q_1$ is the set
$$
\{x_0^0,x_1^0,\dots,x^0_{n_0-1}\}.
$$
This set contains $n_0$ elements. Since isomorphisms map orbits to orbits, the orbit of the element $\varphi(x_0^0)$ also contains $n_0$ elements.

By the definition of the operation $\triangleright$ on $Q_1$, the quandle $Q_1$ contains exactly $n_1+n_2+\dots +n_{N-1}$ elements $y$ such that $y\triangleright x_0^0\neq x_0^0$. Therefore in $Q_2$ there are exactly $n_1+n_2+\dots +n_{N-1}$ elements $y$ such that $y* \varphi(x_0^0)\neq \varphi(x_0^0)$. Clearly, the element $\varphi(x_0^0)$ is not among these $n_1+n_2+\dots +n_{N-1}$ elements. By the definition of the operation $*$ on $Q_2$, the $n_1+n_2+\dots +n_{N-1}$ elements $y$ of the quandle $Q_2$ satisfying $y* \varphi(x_0^0)\neq \varphi(x_0^0)$ lie in the same orbit of $Q_2$. Therefore, the quandle $Q_2$ has exactly two orbits: one containing $n_0$ elements (the orbit of $\varphi(x_0^0)$), and the other containing $n_1+n_2+\dots +n_{N-1}$ elements. This contradicts the fact that $N>2$. Thus, we have shown that for $N>2$ there exist two non-isomorphic quandles $Q_1, Q_2$ such that $\Gamma(Q_1)= \Gamma(Q_2)=\Gamma(Q)$. Therefore if $Q$  has $N>2$ orbits, then $Q$ is not recognizable by its orbit series tree.
\end{proof}

Using computer verification, we went through all the quandles of order less than or equal to $8$ and found their orbit series trees. It turned out that among the $1986$ non-isomorphic quandles of order less that or equal to $8$ there are $1760$ quandles which belong to $t\mathcal{OS}$. Among these $1760$ quandles there are only $23$ quandles which are recognizable by its orbit series tree in the class $t\mathcal{OS}$. The recognizable quandles are $T_n$ for $1 \leq n \leq 8$ and $T_{m,n}$ for $1 \leq m \leq n$, $3 \leq m + n \leq8$. Since computer verification don't form the main part of the work, we decided not to include the code into the text.

Based on the computational data and Theorem~\ref{theorem about recognizablity} we believe that the following conjecture is true.
\begin{conjecture}\label{conj1}A finite quandle $Q$ from $t\mathcal{OS}$ is recognizable by its orbit series tree in $t\mathcal{OS}$ if and only if $Q\simeq T_n$ or $Q\simeq T_{m,n}$ for appropriate $m,n\in \mathbb{N}$.
\end{conjecture}

\section{Declaration on the use of artificial intelligence}
The authors used AI for proofreading. The mathematical ideas and results presented in the article were conceives of and written by the authors without the aid of AI. The authors take full responsibility for all contents.

{\small

\medskip

\medskip

\noindent
Baojun Li\\
School of Mathematics and Statistics, Nantong University, Jiangsu 226019, P. R. China\\
libj0618@outlook.com

~\\
Timur Nasybullov\\
School of Mathematics and Statistics, Nantong University, Jiangsu 226019, P. R. China\\
Novosibirsk State University, Pirogova 1, 630090 Novosibirsk, Russia\\
Sobolev Institute of Mathematics, Acad. Koptyug avenue 4, 630090 Novosibirsk, Russia\\
timur.nasybullov@mail.ru

~\\
Xueqi Yan\\
Novosibirsk State University, Pirogova 1, 630090 Novosibirsk, Russia\\
yanxueqisnnu@163.com
}
\end{document}